\documentclass[a4paper,10pt]{amsart}

\usepackage{amsrefs}
\usepackage{amsfonts,mathrsfs}
\usepackage{amsthm}
\usepackage{amssymb}
\usepackage{enumerate}
\usepackage{tikz-cd}
\usepackage{cleveref}
\usepackage{enumitem}
\usepackage[obeyFinal,textsize=footnotesize]{todonotes} 
\usepackage{soul}

\theoremstyle{definition}

\theoremstyle{plain}

\newtheorem*{thm*}{Theorem}

\newtheorem*{cor*}{Corollary}

\newtheorem*{con*}{Conjecture}

\newtheorem*{verm*}{Vermutung}

\theoremstyle{definition}

\usepackage{mathrsfs}

\newcommand{\R}{{\mathbb R}}

\newcommand{\Q}{{\mathbb Q}}

\newcommand{\Z}{{\mathbb Z}}

\title[Sphere-packing in dimension 26]{A sphere-packing in dimension 26 better than the laminated lattice}

\author{Mario Kummer}
\address{Technische Universit\"at Dresden, Germany} 
\email{mario.kummer@tu-dresden.de}

\begin{document}
	\begin{abstract}
We report a periodic set in $\R^{26}$ whose center density exceeds $1/\sqrt{3}$, the center density of the laminated lattice $\Lambda_{26}$.
\end{abstract}

	\maketitle

Before this note and according to Henry Cohn's table \cite{CohnSpherePacking}, the best packing density known for congruent spheres in $\R^{26}$ was achieved by the laminate lattice $\Lambda_{26}$, whose center density according to \cite{laminated}*{Table I} is $$1/\sqrt{3}\approx 0.57735...$$
Here we present a periodic set $\Lambda\subset\R^{26}$ whose center density is
\begin{equation*}
    \delta\approx0.57848...
\end{equation*}
and therefore slightly exceeds $1/\sqrt{3}$. The algebraic degree of $\delta$ is
\begin{equation*}
    [\Q(\delta):\Q]=24.
\end{equation*}
At the time of writing, this is the only current record holder with $\delta^2$ irrational.\footnote{We thank Henry Cohn for pointing this out.}

\subsection*{AI Declaration} The set was found using an artificial intelligence system. The text and the accompanying \texttt{mathematica} notebook was written by myself.

\section{The set}
We first define some constants. The number $c\in\R$ is defined to be the smallest positive root of the following polynomial:
\begin{equation*}
\begin{aligned}
&59927040000x^{12}
+ 5166572544000x^{11} \\
&+ 398356059212800x^{10}
- 1409424614282240x^9 \\
&+ 1253948831025984x^8
- 175447854129408x^7 \\
&- 418550683087584x^6
+ 306399773291136x^5 \\
&- 56314890851052x^4
- 29089836890784x^3 \\
&+ 17846598221484x^2
- 3212271638288x \\
&+ 90099193393.
\end{aligned}
\end{equation*}
The number $d\in\R$ is defined as the smallest positive root of this polynomial:
\begin{equation*}
\begin{aligned}
&518400x^{12} - 9388800x^{11}
+ 51860320x^{10} \\
&-77972400x^9 - 11345303x^8
+ 126505736x^7 \\
&-73096898x^6 - 51977488x^5
+ 52689685x^4 \\
&+6605432x^3 - 7033484x^2
- 43248x + 484.
\end{aligned}
\end{equation*}
We consider the lattice $\Gamma\subset\R^{26}$ generated by the columns of the following matrix:
\begingroup
\setlength{\arraycolsep}{0.28em}
\renewcommand{\arraystretch}{1.13}
\[
\resizebox{0.98\linewidth}{!}{$\displaystyle
P=\left(
\begin{array}{@{}*{25}{r}c@{}}
   1 &  0 &  0 &  0 &  0 &  0 &  0 &  0 &  0 &  0 &  0 &  0 &  0 &  0 &  0 &  0 &  0 &  0 &  0 &  0 &  0 &  0 &  0 &  0 & 0 &     0 \\
  -3 &  2 &  0 &  0 &  0 &  0 &  0 &  0 &  0 &  0 &  0 &  0 &  0 &  0 &  0 &  0 &  0 &  0 &  0 &  0 &  0 &  0 &  0 &  0 & 0 &     0 \\
   1 & -2 &  2 &  0 &  0 &  0 &  0 &  0 &  0 &  0 &  0 &  0 &  0 &  0 &  0 &  0 &  0 &  0 &  0 &  0 &  0 &  0 &  0 &  0 & 0 &  1+2c \\
   1 &  0 & -2 &  2 &  0 &  0 &  0 &  0 &  0 &  0 &  0 &  0 &  0 &  0 &  0 &  0 &  0 &  0 &  0 &  0 &  0 &  0 &  0 &  0 & 0 &     0 \\
   1 &  0 &  0 & -2 &  2 &  0 &  0 &  0 &  0 &  0 &  0 &  0 &  0 &  0 &  0 &  0 &  0 &  0 &  0 &  0 &  0 &  0 &  0 &  0 & 0 &     2 \\
   1 &  0 &  0 &  0 & -2 &  2 &  0 &  0 &  0 &  0 &  0 &  0 &  0 &  0 &  0 &  0 &  0 &  0 &  0 &  0 &  0 &  0 &  0 &  0 & 0 &     2 \\
   1 &  0 &  0 &  0 &  0 & -2 &  2 &  0 &  0 &  0 &  0 &  0 &  0 &  0 &  0 &  0 &  0 &  0 &  0 &  0 &  0 &  0 &  0 &  0 & 0 &  1+4c \\
   1 &  0 &  0 &  0 &  0 &  0 & -2 &  2 &  0 &  0 &  0 &  0 &  0 &  0 &  0 &  0 &  0 &  0 &  0 &  0 &  0 &  0 &  0 &  0 & 0 &  1-2c \\
   1 &  0 &  0 &  0 &  0 &  0 &  0 & -2 &  2 &  0 &  0 &  0 &  0 &  0 &  0 &  0 &  0 &  0 &  0 &  0 &  0 &  0 &  0 &  0 & 0 &  1-2c \\
   1 &  0 &  0 &  0 &  0 &  0 &  0 &  0 & -2 &  2 &  0 &  0 &  0 &  0 &  0 &  0 &  0 &  0 &  0 &  0 &  0 &  0 &  0 &  0 & 0 &  1-2c \\
   1 &  0 &  2 &  2 &  0 &  0 &  2 &  0 &  0 & -2 &  4 &  0 &  0 &  0 &  0 &  0 &  0 &  0 &  0 &  0 &  0 &  0 &  0 &  0 & 0 &  1-2c \\
   1 &  0 & -2 &  0 &  2 &  0 &  0 &  0 &  0 &  0 & -4 &  4 &  0 &  0 &  0 &  0 &  0 &  0 &  0 &  0 &  0 &  0 &  0 &  0 & 0 &     2 \\
   1 &  0 &  0 &  0 &  0 &  2 & -2 &  2 &  2 &  2 &  0 & -4 &  4 &  0 &  0 &  0 &  0 &  0 &  0 &  0 &  0 &  0 &  0 &  0 & 0 &  1+2c \\
   1 &  2 &  0 & -2 &  0 &  0 &  2 &  0 & -2 &  0 &  0 &  0 & -4 &  4 &  0 &  0 &  0 &  0 &  0 &  0 &  0 &  0 &  0 &  0 & 0 &  1+2c \\
   1 & -2 &  0 &  0 &  0 &  0 &  0 &  0 &  0 &  0 &  0 &  0 &  0 & -4 &  4 &  0 &  0 &  0 &  0 &  0 &  0 &  0 &  0 &  0 & 0 &     0 \\
   1 &  0 &  0 &  0 &  0 & -2 &  0 & -2 &  0 & -2 &  0 &  0 &  0 &  0 & -4 &  4 &  0 &  0 &  0 &  0 &  0 &  0 &  0 &  0 & 0 &  1+2c \\
   1 &  0 &  0 &  0 & -2 &  2 &  0 &  0 &  0 &  0 &  0 &  0 &  0 &  0 &  0 & -4 &  4 &  0 &  0 &  0 &  0 &  0 &  0 &  0 & 0 &     2 \\
   1 &  2 &  2 &  2 &  0 & -2 & -2 &  2 &  0 &  2 &  0 &  0 &  0 &  0 &  0 &  0 & -4 &  4 &  0 &  0 &  0 &  0 &  0 &  0 & 0 & -3-4c \\
   1 &  0 &  0 & -2 &  0 &  0 &  0 & -2 &  2 & -2 &  0 &  0 &  0 &  0 &  0 &  0 &  0 & -4 &  4 &  0 &  0 &  0 &  0 &  0 & 0 & -3+4c \\
   1 & -2 &  0 &  2 &  0 &  0 &  0 &  0 & -2 &  0 &  0 &  0 &  0 &  0 &  0 &  0 &  0 &  0 & -4 &  4 &  0 &  0 &  0 &  0 & 0 &  1-4c \\
   1 &  0 & -2 &  0 &  2 &  0 &  0 &  0 &  0 &  2 &  0 &  0 &  0 &  0 &  0 &  0 &  0 &  0 &  0 & -4 &  4 &  0 &  0 &  0 & 0 &  1-4c \\
   1 &  0 &  0 &  0 & -2 &  2 &  0 &  2 &  0 &  0 &  0 &  0 &  0 &  0 &  0 &  0 &  0 &  0 &  0 &  0 & -4 &  4 &  0 &  0 & 0 & -3-4c \\
   1 &  2 &  2 &  0 &  2 &  0 &  2 & -2 &  2 &  0 &  0 &  0 &  0 &  0 &  0 &  0 &  0 &  0 &  0 &  0 &  0 & -4 &  4 &  0 & 0 & -3+4c \\
   1 & -2 & -2 & -2 & -2 & -2 & -2 &  0 & -2 & -2 &  0 &  0 &  0 &  0 &  0 &  0 &  0 &  0 &  0 &  0 &  0 &  0 & -4 &  4 & 4 &  1+4c \\
   0 &  0 &  0 &  0 &  0 &  0 &  0 &  0 &  0 &  0 &  0 &  0 &  0 &  0 &  0 &  0 &  0 &  0 &  0 &  0 &  0 &  0 &  0 & -4 & 4 &    -4 \\
   0 &  0 &  0 &  0 &  0 &  0 &  0 &  0 &  0 &  0 &  0 &  0 &  0 &  0 &  0 &  0 &  0 &  0 &  0 &  0 &  0 &  0 &  0 &  0 & 0 &    2h
\end{array}
\right),
$}
\]
\endgroup
The set $\Lambda$ is the sum of $\Gamma$ and the set $F$ of columns of the following matrix:
\begingroup
\setlength{\arraycolsep}{0.47em}
\renewcommand{\arraystretch}{1.43}
\[
\resizebox{0.98\linewidth}{!}{$\displaystyle
\left(\begin{array}{@{}*{8}{c}@{}}
  0 &      0 &      0 &    0 &                 0 &                   0 &                   0 &                 0 \\
  0 &      0 &      2 &    2 &                 0 &                   0 &                   2 &                 2 \\
  0 &     -d &     -d &  -2d &     \frac{1}{2}+c &     \frac{1}{2}+c-d &     \frac{1}{2}+c-d &  \frac{1}{2}+c-2d \\
  0 &      0 &      0 &    0 &                 0 &                   0 &                   0 &                 0 \\
  0 &      0 &      0 &    0 &                 1 &                   1 &                   1 &                 1 \\
  0 &      2 &      0 &    2 &                 1 &                   3 &                   1 &                 3 \\
  0 &      z &     -z &  -2d &  \frac{1}{2}+2c+d &  \frac{1}{2}+2c-d+z &  \frac{1}{2}+2c-d-z &  \frac{1}{2}+2c-d \\
  0 &      0 &      2 &    2 &     \frac{1}{2}-c &       \frac{1}{2}-c &       \frac{5}{2}-c &     \frac{5}{2}-c \\
  0 &      0 &      0 &    0 &     \frac{1}{2}-c &       \frac{1}{2}-c &       \frac{1}{2}-c &     \frac{1}{2}-c \\
  0 &      d &      d &   2d &     \frac{1}{2}-c &     \frac{1}{2}-c+d &     \frac{1}{2}-c+d &  \frac{1}{2}-c+2d \\
  0 &      d &      d &   2d &     \frac{1}{2}-c &     \frac{1}{2}-c+d &     \frac{1}{2}-c+d &  \frac{1}{2}-c+2d \\
  0 &      2 &      2 &    4 &                 1 &                   3 &                   3 &                 5 \\
  0 &      0 &      0 &    0 &     \frac{1}{2}+c &       \frac{1}{2}+c &       \frac{1}{2}+c &     \frac{1}{2}+c \\
  0 &    2-d &    2-d & 4-2d &     \frac{1}{2}+c &     \frac{5}{2}+c-d &     \frac{5}{2}+c-d &  \frac{9}{2}+c-2d \\
  0 &      0 &      0 &    0 &                 0 &                   0 &                   0 &                 0 \\
  0 &      2 &      0 &    2 &     \frac{1}{2}+c &       \frac{5}{2}+c &       \frac{1}{2}+c &     \frac{5}{2}+c \\
  0 &      0 &      0 &    0 &                 1 &                   1 &                   1 &                 1 \\
  0 & 2+2d+z & 2+2d-z & 4+2d & -\frac{3}{2}-2c+d &  \frac{1}{2}-2c+d+z &  \frac{1}{2}-2c+d-z & \frac{5}{2}-2c+3d \\
  0 & 2-2d+z &  -2d-z & 2-2d & -\frac{3}{2}+2c-d &  \frac{1}{2}+2c-d+z & -\frac{3}{2}+2c-d-z & \frac{1}{2}+2c-3d \\
  0 &      z &     -z &   2d &  \frac{1}{2}-2c-d &  \frac{1}{2}-2c+d+z &  \frac{1}{2}-2c+d-z &  \frac{1}{2}-2c+d \\
  0 &      z &    2-z & 2+2d &  \frac{1}{2}-2c-d &  \frac{1}{2}-2c+d+z &  \frac{5}{2}-2c+d-z &  \frac{5}{2}-2c+d \\
  0 &   2d+z & 2+2d-z & 2+2d & -\frac{3}{2}-2c+d & -\frac{3}{2}-2c+d+z &  \frac{1}{2}-2c+d-z & \frac{1}{2}-2c+3d \\
  0 & 2-2d+z & 2-2d-z & 4-2d & -\frac{3}{2}+2c-d &  \frac{1}{2}+2c-d+z &  \frac{1}{2}+2c-d-z & \frac{5}{2}+2c-3d \\
  0 &    2+z &     -z & 2-2d &  \frac{1}{2}+2c+d &  \frac{5}{2}+2c-d+z &  \frac{1}{2}+2c-d-z &  \frac{5}{2}+2c-d \\
  0 &      A &     -A &    0 &                -2 &                -2+A &                -2-A &                -2 \\
  0 &     -B &     -B &  -2B &                 h &                 h-B &                 h-B &              h-2B
\end{array}\right),
$}
\]
\endgroup
where we further defined
\begin{equation*}
\begin{aligned}
z &= d^2 + \frac{c}{2} - \frac{3d}{4}, \\[4pt]
A &= \frac{1}{2} - \frac{3c}{2} + \frac{d}{4} + d^2, \\[4pt]
B &= \frac{1 - 3c + \frac{5d}{2} + 2d^2 - 20cd}
          {\sqrt{12 - 40c^2 - 8d^2}}, \\[4pt]
h &= \sqrt{12 - 40c^2 - 8d^2}.
\end{aligned}
\end{equation*}
\section{The calculations}
We now explain calculations that verify the claims from the introduction. Each statement that is verified computationally is labeled and the \texttt{mathematica} notebook\footnote{Available here https://doi.org/10.5281/zenodo.25638271} refers to these labels. All computations can easily be carried out in other computer algebra systems as well.
We consider the checkerboard lattice $D_{25}$ of integral vectors with even coordinate sum embedded to $\R^{26}$ by setting the last coordinate to zero. Write $p_1,\ldots,p_{26}$ for the columns of $P$ which generate the period lattice $\Gamma$ of $\Lambda$. Letting $L$ be the subgroup generated by $p_1\ldots,p_{25}$, we clearly have
\begin{equation*}
    \Gamma=L\oplus \Z p_{26}.
\end{equation*}
It is apparent from the presentation of $P$ that 
\begin{equation*}
    L=R+4D_{25}
\end{equation*}
with
\begin{equation*}
    R=\left\{\sum_{i=1}^{10}a_ip_i\mid a_1\in\{0,1,2,3\},\, a_2,\ldots,a_{10}\in\{0,1\}\right\}.
\end{equation*}
Therefore, we have
\begin{equation*}
    \Lambda=F+\Gamma=F+L+\Z p_{26}=\underbrace{(F+R)}_{=:F'}+\underbrace{4D_{25}+\Z p_{26}}_{=:\Gamma'}=F'+\Gamma'.
\end{equation*}
We claim that the shortest distance $D$ between two distinct elements of $\Lambda$ is
\begin{equation*}
    D=4\sqrt{2}.
\end{equation*}
As the shortest vector length in $D_{25}$ is $\sqrt{2}$, we only need to prove that there is no shorter distance than $4\sqrt{2}$ in $\Lambda$. A general element of $\Gamma'$ is of the form
\begin{equation*}
    x+k\cdot p_{26}
\end{equation*}
with $x\in4D_{25}$ and $k\in\Z$. The last entry of $x$ is zero and the last entry of $p_{26}$ is
\begin{equation}
    2h>4\sqrt{2}.
\end{equation}
Therefore, any shortest vector in $\Gamma'$ must have $k=0$ and thus has length $4\sqrt{2}$.
Any other distance in $\Lambda$ can be expressed as the distance of two elements of $F'=R+F$ to the lattice $\Gamma'$. Since $R$ is the set of cosets of $4D_{25}$ in $L$ it suffices to compute the distance to $\Gamma'$ of the elements of the form
\begin{equation*}
    r+f_1-f_2
\end{equation*}
with $r\in R$ and $f_1,f_2\in F$. For any $x\in\R^{26}$ we write $\pi(x)$ for the orthogonal projection onto the hyperplane defined by the last coordinate being zero. Then 
\begin{equation}\label{eq:distance}
    \textrm{dist}(x,\Gamma')^2=\min_{k\in\Z}\left(\textrm{dist}(\pi(x+kp_{26}),4D_{25})^2+(x_{26}+2hk)^2\right).
\end{equation}
When computing the minimum on the right-hand side, we may restrict to those values of $k\in\Z$ where $|x_{26}+2hk|<4\sqrt{4}$. To compute the first summand, we define for $v\in\R^{26}$ with the last coordinate zero the vectors $n=\textrm{round}(v)$ and $r=v-n$. Then by \cite{conwaysloanealgo}*{Algorithm 2} one has:
\begin{equation}
    \textrm{dist}(v,D_{25})^2=\|r\|^2+\begin{cases}
        0,&\textrm{ if }\sum_{i=1}^{25}n_i\textrm{ is even,}\\1-2\|r\|_\infty, &\textrm{ otherwise}.
    \end{cases}
\end{equation}
For calculating (\ref{eq:distance}) we can then use
\begin{equation}
    \textrm{dist}(v,4D_{25})^2=16\cdot\textrm{dist}(v/4,D_{25})^2.
\end{equation}
Now we calculate
\begin{equation}
    \min\{\textrm{dist}(r+f_1-f_2,\Gamma')^2\mid r\in R,\,f_1,f_2\in F,\,r\neq0\textrm{ or }f_1\neq f_2\}=32.
\end{equation}
This shows that the shortest distance $D$ between two distinct elements of $\Lambda$ is
\begin{equation*}
    D=\sqrt{32}=4\sqrt{2}.
\end{equation*}
Because $\Lambda$ consists of eight translates of the lattice $\Gamma$, its center density is
\begin{equation}
    \delta=\frac{8\cdot (D/2)^{26}}{\det(P)}=\frac{2}{h}=\frac{2}{\sqrt{12-40c^2-8d^2}}\approx0.57848...
\end{equation}
Finally, one calculate the algebraic degree of $\delta=\frac{2}{h}$:
\begin{equation}
    [\Q(\delta):\Q]=[\Q(h):\Q]=24.
\end{equation}

\bibliographystyle{plain}
\bibliography{biblio}
	
\end{document}